\RequirePackage{plautopatch}
\documentclass[11pt,reqno]{amsart}

\usepackage[a4paper,margin=28mm]{geometry}
\usepackage[T1]{fontenc}
\usepackage{lmodern}
\usepackage{amsmath,amssymb,amsthm,mathtools}
\usepackage{array,booktabs}
\usepackage{microtype,graphicx,scalerel,xcolor}
\usepackage[pdfusetitle]{hyperref}
\usepackage{url}

\hypersetup{
    colorlinks=true,
    pdftitle={Counterexamples to F\"uredi's exponent conjecture},
    pdfauthor={Norihide Tokushige},
}

\usepackage{tikz}
\usetikzlibrary{positioning}
\usetikzlibrary{svg.path}
\definecolor{orcid_color}{HTML}{A6CE39}

\hypersetup{pdfborder={0 0 0}} 
\DeclareRobustCommand{\orcidicon}{%
	\raisebox{.2mm}{\scalerel*{%
	\begin{tikzpicture}[xscale=1,yscale=-1,transform shape]
	\filldraw[color=orcid_color] svg {M256,128c0,70.7-57.3,128-128,128C57.3,256,0,198.7,0,128C0,57.3,57.3,0,128,0C198.7,0,256,57.3,256,128z};
	\filldraw[color=white] svg {M86.3,186.2H70.9V79.1h15.4v48.4V186.2z} svg {M108.9,79.1h41.6c39.6,0,57,28.3,57,53.6c0,27.5-21.5,53.6-56.8,53.6h-41.8V79.1z M124.3,172.4h24.5
		c34.9,0,42.9-26.5,42.9-39.7c0-21.5-13.7-39.7-43.7-39.7h-23.7V172.4z} svg {M88.7,56.8c0,5.5-4.5,10.1-10.1,10.1c-5.6,0-10.1-4.6-10.1-10.1c0-5.6,4.5-10.1,10.1-10.1
		C84.2,46.7,88.7,51.3,88.7,56.8z};
	\end{tikzpicture}}{|}}%
}
\newcommand{\orcid}[1]{\href{https://orcid.org/#1}{\orcidicon}}

\def\R{\mathbb R}
\def\P{\mathbb P}
\DeclareMathOperator{\rk}{rk}
\DeclareMathOperator{\cl}{cl}
\DeclareMathOperator{\IS}{IS}

\renewcommand{\AA}{\mathcal A}
\newcommand{\BB}{\mathcal B}
\newcommand{\CC}{\mathcal C}
\newcommand{\FF}{\mathcal F}
\newcommand{\GG}{\mathcal G}
\newcommand{\HH}{\mathcal H}
\newcommand{\LL}{\mathcal L}
\newcommand{\MM}{\mathcal M}

\newtheorem{theorem}{Theorem}
\newtheorem{lemma}{Lemma}
\newtheorem{claim}{Claim}

\title{Counterexamples to F\"uredi's exponent conjecture} 
\author[Norihide Tokushige]{Norihide Tokushige\,\orcid{0000-0002-9487-7545}}
\address{College of Education, University of the Ryukyus, Nishihara  903-0213, Japan}
\email{hide@cs.u-ryukyu.ac.jp}
\urladdr{https://n-tokushige.github.io/x/}

\begin{document}

\begin{abstract}
For an integer $k\ge1$ and $L\subset\{0,\ldots,k-1\}$, let $m(n,k,L)$ denote the largest size 
of a family of $k$-subsets of an $n$-element set whose distinct two members have intersection 
sizes in $L$. A $(k,L)$-closure system on a $k$-element set $U$ is an intersection-closed family 
$\mathcal C\subset2^U$ containing $U$ such that every proper member has size in $L$. Its rank 
is the minimum size of a subset of $U$ contained in no proper member of $\mathcal C$, and 
${\rm rk}(k,L)$ is the maximum rank of such systems. For every $j\geq 1$, we construct explicit 
pairs $(k_j,L_j)$ such that ${\rm rk}(k_j,L_j)=2j$ and $m(n,k_j,L_j)=\Theta_j(n^{4j/3})$. For 
$j\geq2$, these pairs disprove F\"uredi's exponent conjecture that 
$m(n,k,L)=\Omega_k(n^{{\rm rk}(k,L)-1+\epsilon})$ for some $\epsilon=\epsilon(k,L)>0$.
\end{abstract}
\maketitle

\section{Introduction}
For a finite set $X$, let $2^X$ denote the power set, and let $\binom Xi$ denote the family of 
its $i$-element subsets. For a positive integer $n$, write $[n]:=\{1,2,\ldots,n\}$. For sets 
$A,B$, we write $A\subset B$ to mean that $A$ is a subset of $B$ including the case $A=B$.
For a positive integer $k$ and $L\subset\{0,1,\ldots,k-1\}$, a family $\FF\subset\binom{[n]}k$ 
is a \emph{$(k,L)$-system} if $|F\cap F'|\in L$ for all distinct $F,F'\in\FF$. Write $m(n,k,L)$ 
for the maximum possible size of such a family.

A \emph{closure system} on a finite set $U$ is a family $\CC\subset 2^U$ that contains $U$ and 
is closed under intersections. Write $\CC^-:=\CC\setminus\{U\}$. If, moreover, $|U|=k$ and 
$|C_1\cap C_2|\in L$ for all, not necessarily distinct, $C_1,C_2\in\CC^-$, then $\CC$ is called 
a \emph{$(k,L)$-closure system}. The closure operator is 
$\cl_{\CC}(S)=\bigcap\{C\in\CC:S\subset C\}$ and rank of $\CC$ is 
$\rk(\CC)=\min\{|S|:\cl_{\CC}(S)=U\}$. Then the rank of $(k,L)$-closure systems is defined by
\[
 \rk(k,L):=\max\{\rk(\CC): \CC\text{ is a $(k,L)$-closure system}\}.
\]
We use the conventions $m(n,0,\emptyset)=1$ and $\rk(0,\emptyset)=0$.

All asymptotic statements are for $n\to\infty$, with the remaining parameters fixed. Subscripts 
indicate the allowed dependence of the implicit constants. 
F\"uredi~\cite[Section~9.6]{Furedi1991} proved that $m(n,k,L)=O_k(n^{\rk(k,L)})$ and conjectured
\cite[(9.13)]{Furedi1991} that
\begin{align*}
m(n,k,L)=\Omega_k(n^{\rk(k,L)-1+\epsilon}) 
\text{ for some }\epsilon=\epsilon(k,L)>0.
\end{align*}
The conjecture holds when $\rk(k,L)=2$~\cite{Furedi1991} and when $k\le12$~\cite{FOT1996,T2006}.
It also holds when $k>b>t\geq2$, a Steiner system $S(t,b,k)$ exists, and 
$L=\{0,1,\ldots,t-1,b\}$~\cite{RT,ST}.

We found that the conjecture fails for $k=15$ and $L=\{0,2,3,7,8\}$ or $L=\{0,3,4,8,9\}$. In both
cases $\rk(k,L)=3$ and $m(n,k,L)=\Theta(n^2)$. More generally, the same conclusion holds for
$k=3(a+t)$, $L=\{0,a,a+1,2a+t,2a+t+1\}$, where $a,t\geq2$ are integers and 
$(a,t)\notin\{(2,2),(2,5)\}$. We will not discuss these examples here. Instead, we construct a 
family for which the gap between rank and exponent is unbounded.

For sets $A,B$ of integers and an integer $d$, write
$A+B=\{a+b:a\in A,\ b\in B\}$ and $dA=\{da:a\in A\}$.
We also write $a+B$ for $\{a\}+B$.
Let $k_0=0$, $\widehat L_0=\{0\}$, and $L_0=\emptyset$. For $j\ge1$, define
\begin{align}
 a_j&=25(5k_{j-1}+1), & k_j&=6a_j+4+5k_{j-1}, \notag\\
 \widehat L_j &=\{0,a_j,3a_j+1,6a_j+4\}+5\widehat L_{j-1}, & L_j&=\widehat L_j\setminus\{k_j\}.
 \label{eq:1}
\end{align}
Then $k_j\in\widehat L_j$ and $\widehat L_j=L_j\cup\{k_j\}$.

\begin{theorem}\label{thm:main}
For every $j\ge1$, the parameters in~\eqref{eq:1} satisfy
\[
 \rk(k_j,L_j)=2j,
 \qquad
 m(n,k_j,L_j)=\Theta_j(n^{4j/3}).
\]
\end{theorem}

For example, $\rk(k_2,L_2)=4$ and $m(n,k_2,L_2)=\Theta(n^{8/3})$, where $k_2=116424$ and
\begin{align*}
L_2&=\{0,125,380,770\}\cup\{19275,19400,19655,20045\}\\
&\qquad\cup\{57826,57951,58206,58596\}\cup\{115654,115779,116034\}.
\end{align*}

\section{Proof of Theorem~\ref{thm:main}}
F\"uredi's structure theorem~\cite[Theorem~$1'$ and Remark~1]{Furedi} relates $(k,L)$-systems to
$(k,L)$-closure systems. A family $\FF\subset\binom{[n]}k$ is $k$-partite if its vertex set $[n]$
has a partition $V_1\sqcup\cdots\sqcup V_k$ such that $|F\cap V_i|=1$ for every $F\in\FF$ and 
$i\in[k]$. Let $\pi:[n]\to[k]$ be a projection such that $\pi(v)=i$ for $v\in V_i$. The family 
is \emph{homogeneous} if $\{\{\pi(v):v\in F\cap F'\}:F'\in\FF\}$ is independent of $F\in\FF$. 
(The definitions in \cite{FOT1996, ST, T2006} exclude $F'=F$.) The common family is its 
\emph{intersection structure}, denoted by $\IS(\FF)$. We use the following form (e.g., 
\cite[Theorem 4]{T2006}).

\begin{theorem}[F\"uredi]\label{thm:Furedi}
For fixed $k\geq2$ and $L\subset\{0,\ldots,k-1\}$, there is $c=c(k,L)>0$ such that every nonempty
$(k,L)$-system $\FF$ contains a homogeneous $k$-partite subfamily $\FF^*$ with 
$|\FF^*|\geq c|\FF|$ and with a $(k,L)$-closure system $\IS(\FF^*)$.
\end{theorem}

Let $U$ be a finite set. A function $f:2^U\to\R$ is called a \emph{polymatroid function} if it is
normalized ($f(\emptyset)=0$), monotone ($f(A)\leq f(B)$ for $A\subset B$), and submodular 
($f(A)+f(B)\geq f(A\cup B)+f(A\cap B)$). For a closure system $\CC\subset 2^U$, we say that $f$ 
is $\CC$-\emph{compatible} if $f(S)=f(\cl_\CC(S))$ for every $S\subset U$. Call $f$ 
$\CC$-\emph{admissible} if it is a $\CC$-compatible polymatroid function satisfying 
$f(\{x\})\leq1$ for every $x\in U$.

Let $X$ be a random variable uniformly distributed on a nonempty family 
$\mathcal F^*\subset\binom{[n]}k$ in Theorem~\ref{thm:Furedi}, that is, $\P[X=F]=1/|\FF^*|$ for 
every $F\in\FF^*$. For $S\subset[k]$ and $F\in\FF^*$, let $F_S=\{x\in F:\pi(x)\in S\}$, and 
define the random variable $X_S$ by $X_S=F_S$ whenever $X=F$. For $n\geq2$, define the 
\emph{normalized entropy} $h:2^{[k]}\to\R_{\geq0}$ by
\begin{align*}
h(S):=H(X_S)/\log n,
\end{align*}
where $H$ denotes Shannon entropy and $\log n=\log_e n$. Entropy satisfies $H(X_\emptyset)=0$, 
$H(X_A)\leq H(X_B)$ if $A\subset B$, and
\[
H(X_A)+H(X_B)\geq H(X_{A\cup B})+H(X_{A\cap B})
\qquad(A,B\subset[k]).
\]
Thus, $h$ is a polymatroid function. Each $X_{\{i\}}$ has at most $n$ possible values, so $h$ 
satisfies $h(\{i\})\leq 1$ for every $i\in[k]$ (see, e.g., \cite[Lemma~1]{ST}). If $F,G\in\FF^*$
and $F_S=G_S$, then $\{\pi(x):x\in F\cap G\}$ contains $S$, and it also contains $\cl_\CC(S)$, 
where $\CC=\IS(\FF^*)$. Thus $X_S$ determines $X_{\cl_\CC(S)}$, and $h$ is $\CC$-compatible.
Consequently, $h$ is $\CC$-admissible. Moreover, $h([k])=(\log|\FF^*|)/\log n$.
See \cite{KT,ST} for related uses of entropy in this setting.

\begin{lemma}\label{lem:1}
Let $k\geq2$ and $L\subset\{0,1,\ldots,k-1\}$. 
\begin{itemize}
\item[(i)] 
Let $\beta\geq0$. If $h([k])\leq\beta$ for every $(k,L)$-closure system $\CC$ on $[k]$ and every
$\CC$-admissible function $h$, then $m(n,k,L)=O_k(n^\beta)$. 
\item[(ii)] Let $0<\theta\leq 1$. Then 
$m(\lfloor\theta n\rfloor,k,L)=\Omega_{\theta, k}(m(n,k,L))$.
\end{itemize}
\end{lemma}

\begin{proof}
(i) For $n\geq k$, take a $(k,L)$-system $\FF$ with $|\FF|=m(n,k,L)$ and apply 
Theorem~\ref{thm:Furedi}. For $\CC=\IS(\FF^*)$ and $h(S)=H(X_S)/\log n$, the hypothesis gives
$|\FF|\leq c^{-1}|\FF^*|\leq c^{-1}n^\beta$.

\noindent
(ii) By averaging over all $\lfloor \theta n\rfloor$-subsets of $[n]$, we have 
$m(\lfloor \theta n\rfloor,k,L)\geq m(n,k,L)\binom{\lfloor \theta n\rfloor}k /\binom nk$, and 
$\binom{\lfloor \theta n\rfloor}k /\binom nk=\Omega_{\theta,k}(1)$.
\end{proof}

\begin{lemma}\label{lem:2}
Let $k\geq2$ and $L\subset\{0,1,\ldots,k-1\}$. For every fixed integer $d\geq2$,
\[
 \rk(dk,dL)=\rk(k,L),
 \qquad
 m(n,dk,dL)=\Theta_{k,d}\bigl(m(n,k,L)\bigr).
\]
\end{lemma}

\begin{proof}
Let $\CC=\{C_1,\ldots,C_t\}\subset 2^U$ be a $(dk,dL)$-closure system with $|U|=dk$ and 
$\rk(\CC)=\rk(dk,dL)$. For $x,y\in U$, define $x\sim y$ if either $x,y\in C_i$ or 
$x,y\not\in C_i$ for every $i\in[t]$. Then, each equivalence class has size divisible by $d$. 
Indeed, the size of equivalence class is written as 
$|(\bigcap_{i\in I}C_i)\setminus(\bigcup_{j\not\in I}C_j)|$ for $I\subset[t]$, and expanding 
this using inclusion-exclusion, the size is expressed as an integer combination of 
$|C_i|\in d(L\cup\{k\})$, which is a multiple of $d$.

Split each class into blocks of $d$ vertices so that $U=B_1\sqcup\cdots\sqcup B_k$. Call this 
procedure \emph{Venning}. Choose one representative $v_j$ from each block $B_j$, and let 
$R=\{v_1,\ldots,v_k\}$. Every $B_j$ and $C_i$ satisfies either $B_j\subset C_i$ or 
$B_j\cap C_i=\emptyset$. Thus, $\CC_R:=\{C_i\cap R:i\in[t]\}$ is a $(k,L)$-closure system. 
Define a map $\pi:U\to R$ by $x\mapsto v_j$ for $x\in B_j$. Then, $\cl_\CC(S)=U$ if and only if 
$\cl_{\CC_R}(\pi(S))=R$, and $|\pi(S)|\leq|S|$, with $\pi(S)=S$ for $S\subset R$. Thus, 
$\rk(\CC_R)=\rk(\CC)$ and $\rk(dk,dL)\leq\rk(k,L)$. The converse is easier. Take a 
$(k,L)$-closure system, and replace each vertex with $d$ copies. This produces a 
$(dk,dL)$-closure system of the same rank, which shows $\rk(dk,dL)\geq\rk(k,L)$.

Let $\FF\subset\binom{[n]}{dk}$ be a $(dk,dL)$-system with $|\FF|=m(n,dk,dL)$, and extract a 
$dk$-partite $(dk,dL)$-system $\FF^*$ with $|\FF^*|=\Theta_{dk}(|\FF|)$ using 
Theorem~\ref{thm:Furedi}. By Venning applied to $\IS(\FF^*)$, partition $[dk]$ into blocks of 
size $d$ and choose representatives $R\subset[dk]$. Let $V_1\sqcup\cdots\sqcup V_{dk}$ be the 
vertex partition of $\FF^*$, and set $F_R=F\cap\bigcup_{j\in R}V_j$ for $F\in\FF^*$. For 
$F,F'\in\FF^*$, the set $\{i\in[dk]:F\cap V_i=F'\cap V_i\}$ belongs to $\IS(\FF^*)$ and is a 
union of blocks. Hence $|F_R\cap F'_R|=|F\cap F'|/d$. Thus, 
$\GG=\{F_R:F\in\FF^*\}\subset\binom{[n]}k$ is a $(k,L)$-system,
$|\FF^*|=|\GG|$, and $m(n,dk,dL)=O_{d,k}(m(n,k,L))$ follows.

Finally, take a $(k,L)$-system $\FF\subset\binom{[n_0]}k$ with $|\FF|=m(n_0,k,L)$. By replacing 
each vertex with $d$ copies, we get a $(dk,dL)$-system $\HH\subset\binom{[dn_0]}{dk}$ with 
$|\HH|=|\FF|$. This gives us that $m(\lfloor n/d\rfloor,k,L)=O_{d,k}(m(n,dk,dL))$. By 
Lemma~\ref{lem:1} (ii), $m(\lfloor n/d\rfloor,k,L)=\Omega_{d,k}(m(n,k,L))$. Hence, 
$m(n,k,L)=O_{d,k}(m(n,dk,dL))$.
\end{proof}

\begin{lemma}\label{lem:3}
For an integer $a\geq 1$, let $u=6a+4$ and $L=\{0,a,3a+1\}$. Then there is a $(u,L)$-closure 
system of rank two, and $m(n,u,L)=\Omega_a(n^{4/3})$.
\end{lemma}

\begin{proof}
Let $q\geq4$ be an integer. For $(x_1,x_2,x_3,x_4)\in[q]^4$, let $\lambda(x_1,x_2,x_3,x_4)$ be 
a $u$-tuple defined by
\[
 (x_1x_2,\ldots,x_1x_2,\,x_1x_3,\ldots,x_1x_3,\,\ldots,x_3x_4,\ldots,x_3x_4,\,
x_1x_2x_3,x_1x_2x_4,x_1x_3x_4,x_2x_3x_4),
\]
where each pair occurs $a$ times, and we write $x_ix_j$ for the ordered pair $(x_i,x_j)$ and 
$x_ix_jx_l$ for the ordered triple $(x_i,x_j,x_l)$. We identify a $u$-tuple $(y_1,\ldots,y_u)$ 
with the $u$-set $\{(i,y_i):i\in[u]\}$. For example, if $a=2$, then 
\begin{align*}
\lambda(x,y,z,w)&=(xy,xy,xz,xz,xw,xw,yz,yz,yw,yw,zw,zw,xyz,xyw,xzw,yzw)\\
&=\{
\{1,(x,y)\}, \{2,(x,y)\}, \{3,(x,z)\}, \{4,(x,z)\}, \{5,(x,w)\}, \{6,(x,w)\}, \\
&\qquad\{7,(y,z)\}, \{8,(y,z)\}, \{9,(y,w)\}, \{10,(y,w)\}, \{11,(z,w)\}, \{12,(z,w)\}, \\
&\qquad\{13,(x,y,z)\}, \{14,(x,y,w)\}, \{15,(x,z,w)\}, \{16,(y,z,w)\} 
\}.
\end{align*}
Define
\[
 \FF:=\{\lambda(x_1,x_2,x_3,x_4):(x_1,x_2,x_3,x_4)\in[q]^4\}.
\]
Then, $|\lambda(x_1,x_2,x_3,x_4)\cap \lambda(x'_1,x'_2,x'_3,x'_4)|=a\binom t2+\binom t3$, where 
$t:=|\{i:x_i=x'_i\}|$. Moreover, the size of intersection is in $\{0,a,3a+1,u\}$, and the value 
$u$ appears only when $t=4$. Thus, $\FF$ is a $(u,L)$-system on $a\binom 42q^2+\binom 43q^3$ 
vertices, and $|\FF|=q^4$. For sufficiently large $n$, taking $q=\lfloor(n/u)^{1/3}\rfloor$ 
gives a family on at most $n$ vertices with $q^4=\Omega_a(n^{4/3})$ members. Thus, 
$m(n,u,L)=\Omega_a(n^{4/3})$.

Write $\lambda(1,2,3,4)=(y_1,y_2,\ldots,y_u)$, and let 
$C_S=\{i\in[u]:\text{every entry of }y_i\text{ belongs to }S\}$ for $S\subset[4]$. (For example,
if $a=2$, then $y_1=y_2=(1,2)$, $y_7=y_8=(2,3)$, $y_{13}=(1,2,3)$, etc., and 
$C_{\{1,2,3\}}=\{1,2,3,4,7,8,13\}$.) Then, $\CC:=\{C_S:S\subset[4]\}$ is a $(u,L)$-closure 
system on $U=[u]$. If $S\subset U$ and $|S|\leq1$, then $\cl_\CC(S)\neq U$, while 
$\cl_\CC(\{1,6a\})=U$. Thus, $\rk(\CC)=2$.
\end{proof}

Let $a,b,u,v$ be nonnegative integers satisfying the following:
\begin{align}\label{eq:2}
b\geq 0,\qquad 5|b,\qquad a=25(b+1),\qquad u=6a+4,\qquad v=u+b, 
\end{align}
where $5|b$ means that $b$ is divisible by 5.

\begin{lemma}\label{lem:4}
For parameters in \eqref{eq:2}, let $T\subset\{0,5,\ldots,b\}$ and $Q=T\cup(a+T)\cup(3a+1+T)$. 
Then, $\rk(v,Q)\leq2$ and $m(n,v,Q)=O_v(n^{4/3})$.
\end{lemma}

\begin{proof}
Take an arbitrary $(v,Q)$-closure system $\CC\subset 2^U$. If $\cl_\CC(\{x\})=U$ for some 
$x\in U$, then $\rk(\CC)\leq1$ and every $\CC$-admissible function $h$ satisfies 
$h(U)=h(\{x\})\leq1$. So we may assume that every $x\in U$ is contained in some $C\in\CC^-$, and
\[
U=\bigcup_{C\in\CC^-}C. 
\]
Call $C\in\CC^-$ \emph{small} if $|C|\in T\cup(a+T)$, \emph{middle} otherwise. (The \emph{large}
part will be added later in Lemma~\ref{lem:5}.) If $C$ is small, then $|C|\equiv 0\pmod 5$ and 
$|C|\leq a+b$. If $C$ is middle, then $|C|\equiv 1\pmod 5$ and $3a+1\leq|C|\leq 3a+1+b$.

For middle sets $A,B$, write $A\sim B$ if $A\cap B$ is middle. This is an equivalence relation. 
For transivity, if $A\sim B$ and $B\sim C$, then 
$|A\cap C|\geq|A\cap B\cap C|\geq|A\cap B|+|B\cap C|-|B|\geq 2(3a+1)-(3a+1+b)=3a+1-b>a+b$, and 
so $A\sim C$. Let $\MM$ be the family of middle sets with equivalence class 
$\MM_1,\ldots,\MM_s$. Each class is closed under intersections, and its total intersection
\[
C_i:=\bigcap_{C\in\MM_i}C 
\]
belongs to the same class. Call $C_i$ the \emph{core} of $\MM_i$. 

Since $3a+1\leq|C_i|\leq 3a+1+b$ and $C_i\cap C_j$ $(i\neq j)$ is small, it follows that
$|C_i\cap C_j|\leq a+b$. In particular, if $C\in\MM_i$, then $C_i\subset C$ and 
$|C\setminus C_i|\leq b$.

\begin{claim}
There are exactly four cores, that is, $s=4$.
\end{claim}

\begin{proof}
By inclusion-exclusion, 
$v=|U|=\sum_{\emptyset\neq\AA\subset \CC^-}(-1)^{|\AA|+1}\left|\bigcap_{A\in\AA}A\right|$.
If $\AA$ contains a small set or middle sets from different classes, then $\bigcap_{A\in\AA} A$ 
is small and $|\bigcap_{A\in\AA} A|\equiv0\pmod5$. If $\emptyset\neq\AA\subset\MM_i$, then 
$\bigcap_{A\in\AA} A$ is middle and $|\bigcap_{A\in\AA} A|\equiv1\pmod 5$. Thus,
\[
4\equiv v\equiv\sum_{i=1}^s\sum_{\emptyset\neq\AA\subset\MM_i}(-1)^{|\AA|+1}
=\sum_{i=1}^s\sum_{j=1}^{|\MM_i|}(-1)^{j+1}\binom{|\MM_i|}j
=\sum_{i=1}^s1=s \pmod5.
\]

To show that $s=4$, suppose, to the contrary, that $s\geq 5$. For $x\in U$, let 
$d(x):=|\{i\in[5]:x\in C_i\}$. Note that $\binom d2\geq2d-3$ for any nonnegative integer $d$. 
Hence,
\begin{align*}
10(a+b)&\geq\sum_{1\leq i<j\leq 5}|C_i\cap C_j|=\sum_{x\in U}\binom{d(x)}2
\geq\sum_{x\in U}(2d(x)-3)\\
&=2\sum_{i=1}^5|C_i|-3v\geq 10(3a+1)-3(6a+4+b)=12a-3b-2,
\end{align*}
which reduces to $2a\leq13b+2$, a contradiction. Thus, $5>s\equiv4\pmod 5$ and $s=4$.
\end{proof}

The number of vertices in $C_i$ covered by small sets is a multiple of 5, while $|C_i|$ is not. 
Thus, there is $x_i\in C_i$ such that no small sets contain $x_i$. Then, $x_i\in C\in\CC^-$ 
implies $C\in\MM_i$. (Recall that if $x_i\in D\in\MM_j$ $(j\neq i)$, then $C_i\cap D$ is small.)
Thus, $\cl_\CC(\{x_i\})=C_i$. There are no middle sets containing $C_i\cup C_j$ $(i\neq j)$, and
so $\cl_\CC(C_i\cup C_j)=U$. Therefore, $\cl_\CC(\{x_i,x_j\})=U$ and $\rk(\CC)\leq 2$. This 
holds for any $(v,Q)$-closure system $\CC$, and it follows that $\rk(v,Q)\leq 2$. 

Let $V=\bigcup_{i=1}^4C_i$ and $p_j=\sum_{I\in\binom{[4]}j}|\bigcap_{i\in I}C_i|$ for $j\in[4]$.
Let $1\leq i<j\leq 4$. Since $|V|=p_1-p_2+p_3-p_4\geq p_1-p_2$, we have
$|C_i\cap C_j|+5(a+b)\geq p_2\geq p_1-|V|\geq 4(3a+1)-v=6a-b$,
and $a+b\geq|C_i\cap C_j|\geq a-6b>b$. Thus, $|C_i\cap C_j|\in a+T$, and $|C_i\cap C_j|\geq a$.

Next let $1\leq i<j<l\leq 4$. Then,
\[
|C_i\cap C_j\cap C_l|\leq p_3-p_4=p_2-p_1+|V|\leq6(a+b)-4(3a+1)+v=7b<a,
\]
and $|C_i\cap C_j\cap C_l|\in T$. This gives us that $|C_i\cap C_j\cap C_l|\leq b$.

Put $D=C_1\cap C_2$ and $E=C_3\cap C_4$. Then, $|D\cup E|=|D|+|E|-|D\cap E|\geq 2a-b>a+b$,
and no small sets contain $D\cup E$. For $i\in\{1,2\}$ and $C\in\MM_i$, we have 
$|C\setminus C_i|\leq b$, and
\[
 |E\setminus C_i|=|E|-|C_i\cap C_3\cap C_4|\geq a-b>b.
\]
Thus, $E\not\subset C$. Similarly, if $C\in\MM_3\cup\MM_4$, then $D\not\subset C$. Hence,
$\cl_\CC(D\cup E)=U$.

Let $h$ be any $\CC$-admissible function. Using $h(\{x_i\})=h(\cl_\CC(\{x_i\}))$ and 
$\cl_\CC(\{x_i\})=C_i$,
\[
 2\geq h(\{x_1\})+h(\{x_2\})=h(C_1)+h(C_2)\geq h(C_1\cap C_2)+h(C_1\cup C_2)=h(D)+h(U),
\]
and similarly, $2\geq h(E)+h(U)$. We also have
\[
 h(D)+h(E)\geq h(D\cap E)+h(D\cup E)\geq h(D\cup E)=h(\cl_\CC(D\cup E))=h(U).
\]
Adding these inequalities, we get $4\geq 3h(U)$, and $m(n,v,Q)=O_v(n^{4/3})$ by 
Lemma~\ref{lem:1} (i).
\end{proof}

\begin{lemma}\label{lem:5}
For parameters in \eqref{eq:2}, let $b\in T\subset\{0,5,\ldots,b\}$, $P=T\setminus\{b\}$ 
$(P=\emptyset$ if $b=0)$, and put
\begin{equation*}
 \Lambda=\bigl(\{0,a,3a+1,u\}+T\bigr)\setminus\{v\}.
\end{equation*}
Then $\rk(v,\Lambda)=2+\rk(b,P)$ and $m(n,v,\Lambda)=\Theta_b\!\left(n^{4/3}m(n,b,P)\right)$.
\end{lemma}

\begin{proof}
Let $L=\{0,a,3a+1\}$, $Q=T\cup(a+T)\cup(3a+1+T)$. Then, $\max Q=3a+1+b<u$, and every element of 
$u+P$ is at least $u$. Moreover, $\Lambda=Q\sqcup(u+P)$ if $P\neq\emptyset$.

\begin{claim}
$\rk(v,\Lambda)\geq 2+\rk(b,P)$. 
\end{claim}
\begin{proof}
Take disjoint sets $U_0,U_1$ of sizes $u,b$. Choose a $(u,L)$-closure system 
$\CC_0\subset 2^{U_0}$ of rank two from Lemma~\ref{lem:3}, and a $(b,P)$-closure system 
$\CC_1\subset 2^{U_1}$ with $\rk(\CC_1)=\rk(b,P)$. Then 
$\CC:=\{C_0\sqcup C_1:C_0\in\CC_0,\,C_1\in\CC_1\}$ is a $(v,\Lambda)$-closure system with 
$\rk(\CC)=2+\rk(b,P)$.
\end{proof}

\begin{claim}
$m(n,v,\Lambda)=\Omega_b(n^{4/3}m(n,b,P))$. 
\end{claim}
\begin{proof}
Partition $[n]=N_0\sqcup N_1$ with $|N_0|=\lfloor n/2\rfloor$, $|N_1|=\lceil n/2\rceil$. On 
$N_0$, take a $(u,L)$-system $\AA$ of size $m(|N_0|,u,L)$, and on $N_1$, take a $(b,P)$-system 
$\BB$ of size $m(|N_1|,b,P)$. Define $\FF:=\{A\sqcup B:A\in\AA,\,B\in\BB\}$. For $F,F'\in\FF$, 
$|F\cap F'|\in(L\cup\{u\})+(P\cup\{b\})=\Lambda\cup\{v\}$, and $|F|=|F'|=v$. Thus, $\FF$ is a 
$(v,\Lambda)$-system. By Lemma~\ref{lem:1} (ii) and Lemma~\ref{lem:3}, we have
\[
|\FF|=|\AA||\BB|=\Omega_b(m(n,u,L)\,m(n,b,P))
=\Omega_b(n^{4/3}\,m(n,b,P)). \qedhere 
\]
\end{proof}

\begin{claim}
$\rk(v,\Lambda)\leq 2+\rk(b,P)$. 
\end{claim}

\begin{proof}
Let $\CC\subset 2^U$ be a $(v,\Lambda)$-closure system. Let $\HH=\{C\in\CC:|C|\geq u\}$. Then 
$\HH$ is closed under intersections. Indeed, for $C,D\in\HH$, it follows that 
$|C\cap D|=|C|+|D|-|C\cup D|\geq 2u-v=u-b>\max Q$, and so $C\cap D\in\HH$. Thus we can choose 
$H_0\subset\bigcap_{C\in\HH}C$ with $|H_0|=u$. Note that $C\in\HH$ implies $H_0\subset C$.
Then $\BB:=\{C\setminus H_0:C\in\HH\}$ is a $(b,P)$-closure system. Choose 
$J\subset U\setminus H_0$ with $\cl_\BB(J)=U\setminus H_0$ and $|J|\leq\rk(b,P)$. Then, 
$J\subset B\in\BB$ implies $B=U\setminus H_0$ because $\cl_\BB(J)=\bigcap\{B\in\BB:J\subset B\}$. 
On the other hand, $\LL:=\{U\}\cup(\CC\setminus\HH)$ is a $(v,Q)$-closure system, and by 
Lemma~\ref{lem:4} there is $I\subset U$ with $\cl_\LL(I)=U$ and $|I|\leq 2$. Then 
$I\subset C\in\CC$ implies $C\in\HH$. Now, suppose that $I\cup J\subset C\in\CC$. Then, 
$J\subset C\setminus H_0\in\BB$ and so $C\setminus H_0=U\setminus H_0$. This together with 
$H_0\subset C$ gives $C=U$. Thus, $\cl_\CC(I\cup J)=U$ and $\rk(\CC)\leq|I|+|J|\leq 2+\rk(b,P)$.
When $b=0$, the same argument gives $H_0=U$ and $\mathcal B=\{\emptyset\}$.
\end{proof}

\begin{claim}
$m(n,v,\Lambda)=O_b(n^{4/3}m(n,b,P))$. 
\end{claim}
\begin{proof}
Let $\FF\subset\binom{[n]}v$ be a nonempty $(v,\Lambda)$-system. We define a distance $\delta$ 
on $\FF$ by $\delta(A,B)=v-|A\cap B|$. For $A,B\in\FF$, if $|A\cap B|\in u+P$, then 
$\delta(A,B)\leq v-u=b$, and if $|A\cap B|\in Q$, then $\delta(A,B)\geq v-(3a+1+b)=3a+3>2b$. 
Thus, the distance is either at most $b$ or more than $2b$. In particular, if both $\delta(A,B)$ 
and $\delta(B,C)$ are at most $b$, then $\delta(A,C)\leq\delta(A,B)+\delta(B,C)\leq 2b$, and 
consequently, $\delta(A,C)\leq b$. Therefore, an equivalence relation on $\FF$ is defined by 
$A\sim B$ if and only if $\delta(A,B)\leq b$. Let $t$ be the number of equivalence classes, and 
let $\FF=\FF_1\sqcup\cdots\sqcup\FF_t$ be the corresponding partition. If 
$F_i\in\FF_i$, $F_j\in\FF_j$ $(i\neq j)$, then $|F_i\cap F_j|\in Q$, and 
$t\leq m(n,v,Q)=O_v(n^{4/3})$ by Lemma~\ref{lem:4}.

Fix a class $\FF_i$ and $F_0\in\FF_i$. For $A\subset F_0$ with $r=|A|\leq b$, set
\[
\FF_i(A)=\{F\in\FF_i:A=F_0\setminus F\}. 
\]
For $F\in\FF_i(A)$, write $F=(F_0\setminus A)\sqcup B_F$, where $B_F\subset[n]\setminus F_0$ and
$|B_F|=r$. Choose a fixed set $W\subset F_0$ with $|W|=b-r$. Then, a map 
$f:\FF_i(A)\to\binom{[n]}b$, $F\mapsto B_F\sqcup W$ is injective. For distinct 
$F,F'\in\FF_i(A)$, write $|F\cap F'|=u+p$ with $p\in P$. Since 
$|F\cap F'|=(v-r)+|B_F\cap B_{F'}|$, we have
$|(B_F\sqcup W)\cap (B_{F'}\sqcup W)|=|(B_F\cap B_{F'})\sqcup W|=p$. Thus, the image of $f$ is 
a $(b,P)$-system, and $|\FF_i(A)|\leq m(n,b,P)$. Hence, 
\[
 |\FF_i|=\sum_{r=0}^b\sum_{A\in\binom{F_0}r}|\FF_i(A)|\leq 2^v m(n,b,P).
\]
Finally we obtain $|\FF|=\sum_{i=1}^t|\FF_i|\leq t\, 2^v m(n,b,P)=O_b(n^{4/3}\, m(n,b,P))$.
This argument also applies when $b=0$, in which case all equivalence classes are singletons.
\end{proof}
This completes the proof of Lemma~\ref{lem:5}.
\end{proof}

\begin{proof}[Proof of Theorem~\ref{thm:main}]
Let $j\geq 1$, and apply Lemma~\ref{lem:5} with $b=5k_{j-1}$, $T=5\widehat L_{j-1}$, and 
$P=5L_{j-1}$. Then we get $(k_j,L_j)$ in~\eqref{eq:1} by rewriting $a_j=a$, $k_j=v$, and 
$L_j=\Lambda$. By Lemma~\ref{lem:5} with Lemma~\ref{lem:2} for $j\ge2$ and the conventions 
$\rk(0,\emptyset)=0$ and $m(n,0,\emptyset)=1$ for $j=1$, we obtain
\begin{align*}
\rk(k_j,L_j)&=2+\rk(5k_{j-1},5L_{j-1})=2+\rk(k_{j-1},L_{j-1}),\\
m(n,k_j,L_j)&=\Theta_j\!\left(n^{4/3}m(n,5k_{j-1},5L_{j-1})\right)
=\Theta_j\!\left(n^{4/3}m(n,k_{j-1},L_{j-1})\right).
\end{align*}
Induction proves $\rk(k_j,L_j)=2j$ and $m(n,k_j,L_j)=\Theta_j(n^{4j/3})$.
\end{proof}

\subsection*{Use of AI}
The research was done under the author's direction using AI (ChatGPT, OpenAI). The author has 
independently verified and refined all mathematical arguments, and takes full responsibility 
for this paper.


\begin{thebibliography}{9}
\bibitem{FOT1996}
P. Frankl, K. Ota and N. Tokushige, Exponents of uniform $L$-systems, J. Combin. Theory Ser. A {\bf 75} (1996), no.~1, 23--43; MR1395757

\bibitem{Furedi}
Z. F\"uredi, On finite set-systems whose every intersection is a kernel of a star, Discrete Math. {\bf 47} (1983), no.~1, 129--132; MR0720617

\bibitem{Furedi1991}
Z. F\"uredi, Tur\'an type problems, in {\it Surveys in combinatorics, 1991 (Guildford, 1991)}, 253--300, London Math. Soc. Lecture Note Ser., 166, Cambridge Univ. Press, Cambridge, 1991; MR1161467

\bibitem{KT}
A.~Kupavskii, N.~ Terekhov.
Almost entropic matroids and $(k,L)$-systems.
\href{https://arxiv.org/abs/2610.27892v1}{arXiv:2610.27892v1}.

\bibitem{RT}
V. R\"odl and E. Tengan, A note on a conjecture by F\"uredi, J. Combin. Theory Ser. A {\bf 113} (2006), no.~6, 1214--1218; MR2244143

\bibitem{ST}
T.~Shimizu, N.~Tokushige,
$L$-systems on the large Witt design.
\href{https://arxiv.org/abs/2611.20554}{arXiv:2611.20554}.

\bibitem{T2006}
N. Tokushige, An $L$-system on the small Witt design, J. Combin. Theory Ser. A {\bf 113} (2006), no.~3, 420--434; MR2209702

\end{thebibliography}
\end{document}